\documentclass[11pt]{article}

\usepackage{xspace,amssymb,amsmath,amscd,amsthm,epsfig,
fullpage,etoolbox,stmaryrd}
\usepackage[cal=boondox]{mathalpha}
\makeatletter
\newfont{\footsc}{cmcsc10 at 8truept}
\newfont{\footbf}{cmbx10 at 8truept}
\newfont{\footrm}{cmr10 at 10truept}
\renewcommand{\ps@plain}{%
\renewcommand{\@oddfoot}{\footsc 
  \hfil\footrm\thepage}}
\makeatother
\let\bbmatrix\bordermatrix
\patchcmd{\bbmatrix}{8.75}{8.75}{}{}
\patchcmd{\bbmatrix}{\left(}{\left[}{}{}
\patchcmd{\bbmatrix}{\right)}{\right]}{}{}

\theoremstyle{plain}
\theoremstyle{definition}
\newtheorem{theorem}{Theorem}

\newtheorem{prop}[theorem]{Proposition}

\newtheorem{remark}[theorem]{Remark}
\newtheorem{definition}[theorem]{Definition}
\newtheorem{example}[theorem]{Example}
\newcommand{\trmat}[3]{{}_{#3}[{#1}]_{#2}}

\newcommand{\ov}[1]{\overline{#1}}
\newcommand{\F}{\mathbb{F}}

\newcommand{\Q}{\mathbb{Q}}
\newcommand{\Z}{\mathbb{Z}}

\newcommand{\xx}{\mathbf{x}}
\newcommand{\mcA}{\mathcal{A}}
\newcommand{\mcB}{\mathcal{B}}

\newcommand{\mcFQ}{\mathcal{FQ}}
\newcommand{\mcm}{\mathcal{m}}
\newcommand{\mcM}{\mathcal{M}}
\newcommand{\mcp}{\mathcal{p}}

\newcommand{\mcX}{\mathcal{X}}
\newcommand{\mcY}{\mathcal{Y}}

\newcommand{\al}{\alpha}
\newcommand{\be}{\beta}
\newcommand{\ga}{\gamma}
\newcommand{\la}{\lambda}

\DeclareMathOperator{\BT}{BT}
\DeclareMathOperator{\CBT}{CBT}

\DeclareMathOperator{\Comp}{Comp}
\DeclareMathOperator{\compr}{compr}
\DeclareMathOperator{\FQ}{FQ}
\DeclareMathOperator{\GF}{GF}

\DeclareMathOperator{\id}{id}

\DeclareMathOperator{\nb}{nb}
\DeclareMathOperator{\wneg}{neg}
\DeclareMathOperator{\Par}{Par}
\DeclareMathOperator{\pos}{pos}
\DeclareMathOperator{\QSym}{QSym}
\DeclareMathOperator{\sgn}{sgn}
\DeclareMathOperator{\sort}{sort}

\DeclareMathOperator{\sub}{sub}
\DeclareMathOperator{\Sym}{Sym}

\DeclareMathOperator{\dg}{dg}
\DeclareMathOperator{\wt}{wt}

\newlength{\cellsize}
\newcommand\tableau[1]{
\vcenter{
\let\\=\cr
\baselineskip=-16000pt
\lineskiplimit=16000pt
\lineskip=0pt
\halign{&\tableaucell{##}\cr#1\crcr}}}

\newcommand{\tableaucell}[1]{{%
\def \arg{#1}\def \void{}%
\ifx \void \arg
\vbox to \cellsize{\vfil \hrule width \cellsize height 0pt}%
\else
\unitlength=\cellsize
\begin{picture}(1,1)
\put(0,0){\makebox(1,1){$#1$}}
\put(0,0){\line(1,0){1}}
\put(0,1){\line(1,0){1}}
\put(0,0){\line(0,1){1}}
\put(1,0){\line(0,1){1}}
\end{picture}%
\fi}}

\begin{document} 
\title{The Combinatorics of Quasisymmetric and Monomial Plethysms}
\author{Nicholas A. Loehr}

\maketitle

\begin{abstract}
This paper studies plethysms involving quasisymmetric functions
and monomial symmetric functions. We give combinatorial formulas
for the plethystic substitution of a general ordered alphabet into
the fundamental quasisymmetric function $\FQ_{\al}$,
the monomial quasisymmetric function $M_{\al}$,
and the monomial symmetric function $m_{\la}$. Sign-reversing involutions
establish the equivalence of the two main combinatorial models.
Another involution shows that this combinatorial version of plethysm
agrees with the classical version, defined on symmetric functions by
specifying the action on the power-sum generators. We develop further
combinatorial results for matrices representing the particular plethysm 
$f[\mcX(z-1)]$, which are needed in recent work on the combinatorics of 
Macdonald polynomials.
\end{abstract}

\section{Introduction}
\label{sec:intro}

Plethysm is an algebraic operation on symmetric functions that plays
a prominent role in modern algebraic combinatorics, especially in the
theory of Macdonald polynomials. The plethysm $f[g]$ was originally
defined~\cite{littlewood} for two inputs $f$ and $g$ that are both symmetric
functions. This operation was subsequently extended to 
expressions $f[\mcA]$ where $\mcA$ can be a quite general combinatorial
alphabet (defined in~\S\ref{subsec:comb-alpha}).
The paper~\cite{expose} gives an expository treatment of this version
of plethysm focusing on the interplay between algebraic formulas and
combinatorial models for certain plethystic expressions. Section~4.5
of that paper briefly considers extensions of plethystic notation to
certain expressions of the form $F[\mcA^{\prec}]$, where $F$ is a 
quasisymmetric function and $\mcA$ is a combinatorial alphabet
totally ordered by $\prec$.

In recent work~\cite{loehr-qtmac} developing new bijections for
Macdonald polynomials, we needed rather detailed combinatorial and
bijective information about certain plethysms involving the monomial 
symmetric functions $m_{\la}$ and the monomial quasisymmetric functions
$M_{\al}$. Gessel's fundamental basis of quasisymmetric functions,
here denoted by $\FQ_{\al}$, also appeared in these calculations.

The goal of this paper is to supplement the theory in~\cite{expose} by proving 
some useful general facts about plethysms involving $m_{\la}$, $M_{\al}$,
and $\FQ_{\al}$. Starting with a general combinatorial alphabet $\mcA$ ordered 
by $\prec$, we first give combinatorial definitions for the plethysms
$\FQ_{\al}[\mcA^\prec]$ and $M_{\al}[\mcA^\prec]$ 
(Section~\ref{sec:qsym-pleth}).
Two sign-reversing involutions show that these two definitions are equivalent.
The second definition leads quickly to a combinatorial formula for
$m_{\la}[\mcA^{\prec}]$ that is shown to be independent of the ordering
$\prec$ on the alphabet $\mcA$.

Section~\ref{sec:pleth-comb-alg} 
gives a bijective proof that our combinatorial version
of plethysm really does agree with the classical version for symmetric
functions. The latter can be defined algebraically by defining $p_k[\mcA]$
for each power-sum $p_k$, then extending so that $f\mapsto f[\mcA]$ is an
algebra homomorphism on the algebra of symmetric functions. Our proof
compares explicit combinatorial models for the classical plethysm
$p_{\mu}[\mcA]$ and our quasisymmetric version $p_{\mu}[\mcA^{\prec}]$,
where $\mu$ is any integer partition.

Section~\ref{sec:mat-pleth} applies these results to the particular plethysm
$F[\mcX(z-1)^{\prec}]$, which (when the formal variable $z$ is replaced by
$q$ or $t$) is especially important when studying plethystic axioms
characterizing the modified Macdonald symmetric 
polynomials~\cite{HHL-mac,loehr-qtmac}. We show that for the
orderings of the signed alphabets used in those works,
the transform $F[\mcX(z-1)^{\prec}]$ is indeed quasisymmetric
for any quasisymmetric input $F$. We then consider matrices representing
the map $F\mapsto F[\mcX(z-1)^{\prec}]$ relative to certain choices of
input basis and output basis, notably the $m$-basis of symmetric functions
and the $M$-basis of quasisymmetric functions. The previous results 
translate to combinatorial models for the entries in these matrices.
The matrix relative to the $m$-basis has a dominance-triangularity property,
and we can explicitly compute its diagonal entries, determinant, and
final column.
The special case $z=0$ gives (up to sign) combinatorial formulas for the
forgotten basis of symmetric polynomials, which is the image of the monomial
basis under the isometry $\omega$.

We proceed to all these results after introducing some necessary 
notation and definitions in Section~\ref{sec:backgd}.

\begin{remark}\label{rem:refs} 
Algebraic versions of plethystic operations on quasisymmetric functions  
have been studied by Gessel~\cite{gessel}, 
Malvenuto and Reutenauer~\cite{MR1,MR2},
and Krob, Leclerc, and Thibon~\cite{krob97}; 
see~\cite[Sec.~4]{bertet} for a survey. In particular, 
that survey gives formulas for the monomial and fundamental bases 
evaluated at ordered sums and products of ordered alphabets.
See also~\cite{novelli-thibon} for super versions.
Our approach focuses on the combinatorics of these operations, 
giving explicit models for the plethysms and bijective proofs. Some of the 
resulting matrix entries are dual to formulas in~\cite{krob97}, 
as explained in Remark~\ref{rem:krob1}.
\end{remark}

\section{Background and Notation}
\label{sec:backgd}

\subsection{Compositions}
\label{subsec:comp}

A \emph{composition} of an integer $n\geq 0$ is a list 
$\al=(\al_1,\al_2,\ldots,\al_s)$ of positive integers with
$\al_1+\al_2+\cdots+\al_s=n$.  The \emph{length} of $\al$ is $\ell(\al)=s$.
Let $\Comp(n)$ be the set of compositions of $n$. 

A \emph{brick} of length $k$ is a horizontal array of $k$ unit boxes
joined together.  The \emph{one-row diagram} of a composition $\al$
is a list of bricks of lengths $\al_1,\al_2,\ldots$ all displayed in
a single row. The bricks in this list are sometimes called 
\emph{$\al$-bricks}.  For example, the one-row diagram of $(2,4,2,3)$ is
$\tableau{ {}&{} }\ \tableau{ {}&{}&{}&{} }\ \tableau{ {}&{} }\ 
 \tableau{ {}&{}&{} }$. 
An \emph{$\al$-word in the alphabet $\mcA$} is a word
$w=w_1w_2\cdots w_n$ with each $w_i\in\mcA$, where the letters
of $w$ are used to fill the bricks in the one-row diagram of $\al$.
An example of a $(2,4,2,3)$-word is 
$\tableau{ 5&2 }\ \tableau{ 2 & 3 & 3 & 2}\ \tableau{ 4 & 4 }\ 
\tableau{ 1 & 3 & 2}$. For typographical convenience, we often
write an $\al$-word by putting a bar symbol between adjacent bricks.
Thus, the previous $\al$-word could be written $52|2332|44|132$.
A brick filled with letters is called a \emph{constant} brick
if all the letters in the brick are the same.

Write $[n-1]$ for the set $\{1,2,\ldots,n-1\}$.
There is a natural bijection from the set $\Comp(n)$ onto the set 
of all subsets of $[n-1]$.
Given $\al=(\al_1,\ldots,\al_s)\in\Comp(n)$, the corresponding subset
is $\sub(\al)=\{\al_1,\al_1+\al_2,\ldots,\al_1+\cdots+\al_{s-1}\}$.
For a specified choice of $n$, the inverse bijection maps a subset 
$\{i_1<i_2<\cdots<i_m\}$ of $[n-1]$ to the composition
$(i_1,i_2-i_1,\ldots,i_m-i_{m-1},n-i_m)$.
For example, $\sub((2,4,2,3))=\{2,6,8\}$, while the composition of $11$
corresponding to $\{1,4,7,9,10\}$ is $(1,3,3,2,1,1)$.

The elements $k\in\sub(\al)$ are precisely the positions $k$ in any
$\al$-word $w$ where one brick ends and a new brick begins at position $k+1$.
We call such positions $k$ the \emph{interfaces} between bricks,
while any other position is a \emph{non-interface} within the same brick.

For $\al,\be\in\Comp(n)$, we say \emph{$\be$ refines $\al$} and write
$\be\leq_r\al$ to mean $\sub(\be)\supseteq\sub(\al)$. In terms of the one-row 
diagrams of these compositions, $\be$ refines $\al$ precisely when we can 
obtain the row of bricks for $\be$ by breaking each brick for $\al$ into 
one or more pieces without reordering any of the pieces. 
As suggested by the notation, $\leq_r$ is a partial ordering on $\Comp(n)$;
this poset is isomorphic to the poset of subsets of $[n-1]$
ordered by the containment relation $\supseteq$.

\subsection{Quasisymmetric Functions}
\label{subsec:qsym}

A \emph{quasisymmetric function} is a formal power series $G$ of bounded degree
in the list of formal variables $x_1,x_2,\ldots,x_n,\ldots$ such that the 
following \emph{compression property} holds. For each monomial
$x_{i_1}^{e_1}x_{i_2}^{e_2}\cdots x_{i_s}^{e_s}$ with 
$i_1<i_2<\cdots<i_s$ and $e_1,e_2,\ldots,e_s>0$,
the coefficient of this monomial in $G$ equals 
the coefficient of the corresponding \emph{compressed} monomial
$x_1^{e_1}x_2^{e_2}\cdots x_s^{e_s}$ in $G$.
Write $\QSym$ for the algebra of all quasisymmetric functions with
coefficients in a given field of characteristic zero
(we often use $\Q(q,t)$ as this field).
Write $\QSym^n$ for the vector subspace of $\QSym$ consisting of 
those $G$ where all monomials appearing in $G$ have degree $n$.

Bases of $\QSym^n$ can be indexed by compositions of $n$ or by subsets
of $[n-1]$. Given $\al\in\Comp(n)$ of length $s$, 
write $\xx^{\al}=x_1^{\al_1}x_2^{\al_2}\cdots x_s^{\al_s}$.
The \emph{monomial quasisymmetric function $M_{\al}$} is the sum of
all monomials that compress to $\xx^{\al}$:
\begin{equation}\label{eq:def-M_al}
 M_{\al}=\sum_{1\leq i_1<i_2<\cdots <i_s} 
  x_{i_1}^{\al_1}x_{i_2}^{\al_2}\cdots x_{i_s}^{\al_s}.
\end{equation}
It is immediate from these definitions that $\{M_{\al}:\al\in\Comp(n)\}$
is a basis for the vector space $\QSym^n$.

Gessel's \emph{fundamental quasisymmetric function}~\cite{gessel}, 
indexed here by a composition $\al\in\Comp(n)$, can be defined by the formula
\begin{equation}\label{eq:def-FQ_al}
 \FQ_{\al}=\sum_{\substack{1\leq i_1\leq i_2\leq \cdots \leq i_n:
      \\ k\in\sub(\al)\Rightarrow i_k<i_{k+1}}}
   	x_{i_1}x_{i_2}\cdots x_{i_n}.
\end{equation}
This is the generating function for the set of weakly increasing
$\al$-words $i_1i_2\cdots i_n$ where there is a strict ascent
$i_k<i_{k+1}$ at each interface position $k$ between $\al$-bricks.
The indexed set $\{\FQ_{\al}:\al\in\Comp(n)\}$ is also a basis
for $\QSym^n$. This fact may be deduced from the following well-known 
inclusion-exclusion formulas giving the $M$-expansion of $\FQ_{\al}$ and 
the $\FQ$-expansion of $M_{\al}$: for all compositions $\al$,
\begin{equation}\label{eq:M-vs-FQ}
 \FQ_{\al}=\sum_{\be:\ \be\leq_r\al} M_{\be}; \qquad
   M_{\al}=\sum_{\be:\ \be\leq_r\al} (-1)^{\ell(\be)-\ell(\al)}\FQ_{\be}. 
\end{equation}

\begin{remark}
The classical definitions~\eqref{eq:def-M_al} and~\eqref{eq:def-FQ_al}
may be viewed as special cases of the plethystic 
Definitions~\ref{def:M-pleth} and~\ref{def:FQ-pleth} given below,
taking the alphabet $\mcA$ there to be the standard positive alphabet 
$\mcX$ defined in~\S\ref{subsec:comb-alpha}.
Specializing Theorem~\ref{thm:pleth-M-vs-FQ} to this alphabet gives 
bijective proofs of both expansions in~\eqref{eq:M-vs-FQ}.
\end{remark}

The reader may consult~\cite{qsym-book} for
a more detailed treatment of quasisymmetric functions.

\subsection{Partitions and Symmetric Functions}
\label{subsec:ptn-symm}

A \emph{partition} is a composition with weakly decreasing parts.
Let $\Par(n)$ be the set of partitions of $n$.
The \emph{diagram} of a partition $\mu=(\mu_1,\ldots,\mu_s)$
consists of $s$ rows of unit boxes where row $i$ 
from the top contains $\mu_i$ left-justified boxes. 
We can define this diagram more formally as
$\dg(\mu)=\{(i,j)\in\Z\times\Z: 1\leq i \leq\ell(\mu),1\leq j\leq \mu_i\}$.

We say a formal power series $F$ of bounded degree in the formal
variables $x_1,x_2,\ldots$ is \emph{symmetric} if $F$ is unchanged
under any permutation of these variables. Let $\Sym$ be the algebra
of symmetric functions (over whatever field of coefficients we are using),
and let $\Sym^n$ be the subspace consisting of those $F$ where all
monomials appearing in $F$ have degree $n$.

For a composition $\al$, let $\sort(\al)$ be the partition obtained
by sorting the parts of $\al$ into weakly decreasing order.
For $\la\in\Par(n)$, define the \emph{monomial symmetric function} by
\begin{equation}\label{eq:def-m_la}
 m_{\la}=\sum_{\al:\ \sort(\al)=\la} M_{\al}. 
\end{equation}
Equivalently, $m_{\la}$ is the sum of all distinct monomials that can
be obtained from $\xx^{\la}$ by permuting variables.
The set $\{m_{\la}:\la\in\Par(n)\}$ is a basis for $\Sym^n$.

The only other basis of $\Sym^n$ needed in this paper is the power-sum basis.
For an integer $k>0$, define $p_k=\sum_{i\geq 1} x_i^k$.
For $\mu\in\Par(n)$, define $p_{\mu}=\prod_{j=1}^{\ell(\mu)} p_{\mu_j}$.
As is well-known, $\{p_{\mu}:\mu\in\Par(n)\}$ is a basis for $\Sym^n$.

For more background on symmetric functions, see references such 
as~\cite{loehr-comb,macd,sagan,stanvol2}.

\subsection{Combinatorial Alphabets}
\label{subsec:comb-alpha}

A \emph{combinatorial alphabet} is a set $\mcA$ where each object $a$
in $\mcA$ has a \emph{sign} $\sgn(a)$ and a \emph{weight} $\wt(a)$.
In this paper, we require $\wt(a)$ to be a monic monomial in
a specified set of formal variables that may include $x_i$, $y_i$, $q$, $t$,
$u$, $z$, etc. The set $\mcA$ may be finite or infinite. 
We also require that the \emph{generating function}
$\GF(\mcA)=\sum_{a\in \mcA} \sgn(a)\wt(a)$ formally converges absolutely,
meaning that $\sum_{a\in \mcA} \wt(a)$ (and hence $\GF(\mcA)$ itself)
is a well-defined element of some ring of formal power series or 
formal Laurent series. Thus, for example, we exclude cases such as
$\mcA=\Z$ with all signs positive and $\wt(i)=q^i$ for all $i\in\Z$.

Here are some examples of combinatorial alphabets that frequently appear
in plethystic expressions. First, the \emph{standard positive alphabet}
is $\mcX=\{1,2,3,\ldots\}$ with all signs positive and $\wt(i)=x_i$
for each positive integer $i$. The \emph{standard negative alphabet}
is $-\mcX=\{-1,-2,-3,\ldots\}$ with all signs negative and $\wt(-i)=x_i$
for all $i>0$. The \emph{super alphabet} $\mcX-\mcY$ is the set of nonzero
integers with $\sgn(i)\wt(i)=+x_i$ and $\sgn(-j)\wt(-j)=-y_j$ for $i,j>0$.
When displaying diagrams and words, 
we often write $\ov{i}$ for the negative letter $-i$.
For $N>0$, the finite alphabet $\mcX_N$ is $\{1,2,\ldots,N\}$ with all
signs positive and $\wt(i)=x_i$ for $i\in\mcX_N$. 
For a partition $\mu$, the alphabet $\mcB_{\mu}$ is the set of cells
$(i,j)\in\dg(\mu)$, with positive signs and $\wt((i,j))=t^{i-1}q^{j-1}$.

The symbol $\mcX(z-1)$ denotes the set of nonzero integers, where a positive 
integer $i$ has signed weight $zx_i$ and a negative integer $-j$ has signed 
weight $-x_j$. We often use these two orderings of this combinatorial alphabet:
\begin{equation}\label{eq:order1}
 1\ <_1\ \ov{1}\ <_1\ 2\ <_1\ \ov{2}\ <_1\ \cdots
   \ <_1\ N\ <_1\ \ov{N}\ <_1\ \cdots 
\end{equation}
\begin{equation}\label{eq:order2}
 1\ <_2\ 2\ <_2\ \cdots\ <_2\ N\ <_2\ \cdots\ <_2
   \ \ov{N}\ <_2\ \cdots\ <_2\ \ov{2}\ <_2\ \ov{1}. 
\end{equation}
In~\cite{HHL-mac,loehr-qtmac}, these orderings appear in
combinatorial formulas for the plethystically transformed modified
Macdonald polynomials $\tilde{H}_{\mu}[\mcX(q-1);q,t]$
and $\tilde{H}_{\mu}[\mcX(t-1);q,t]$, respectively.

\section{General Quasisymmetric and Monomial Plethysm}
\label{sec:qsym-pleth}

This section defines the plethysms $\FQ_{\al}[\mcA^{\prec}]$ 
and $M_{\al}[\mcA^{\prec}]$
for any ordered combinatorial alphabet $\mcA^{\prec}$. We give involutions
showing the combinatorial formulas in these two definitions are compatible
with each other. Thus, we can use either version (extending by linearity)
to define $F[\mcA^{\prec}]$ for any quasisymmetric $F$.
We proceed to deduce a combinatorial model for 
$m_{\la}[\mcA^{\prec}]$ that is independent of the ordering $\prec$ on $\mcA$.

\subsection{Combinatorial Model for $\FQ_{\al}[\mcA^{\prec}]$}
\label{subsec:model-FQ-pleth}

Let $\mcA$ be a combinatorial alphabet totally ordered by $\prec$.
For a composition $\al$ of $n$, recall that an $\al$-word in $\mcA$ 
is a word $w=w_1w_2\cdots w_n$ with $w_i\in\mcA$, where consecutive letters 
are grouped into $\al$-bricks of lengths $\al_1,\al_2,\ldots$ in this order.  
For such words, we always use the weight
$\wt(w)=\prod_{k=1}^n \wt(w_k)$ unless otherwise specified.
We sometimes write $w_i>0$ to mean $\sgn(w_i)=+1$
and $w_i<0$ to mean $\sgn(w_i)=-1$.

Versions of the next definition appear in~\cite[Sec.~2.4]{HHLRU},
\cite[Sec.~4]{HHL-mac}, and~\cite[Sec.~4.5]{expose}.  
As explained in~\cite{HHL-mac} and~\cite{expose},
this definition justifies and generalizes some combinatorial formulas for 
plethysms such as $f[\mcX(z-1)]$, where $f$ might be a Schur symmetric function,
a modified Macdonald polynomial, or an LLT symmetric function.

\begin{definition}[Combinatorial Formula for {$\FQ_{\al}[\mcA^\prec ]$}]
\label{def:FQ-pleth}
For $\al\in\Comp(n)$, let $\mcFQ_{\al}[\mcA^\prec ]$ be the following set 
of signed, weighted objects.  
An object is an $\al$-word $w=w_1w_2\cdots w_n$ in $\mcA$ satisfying:
\begin{itemize}
\item (FQ1)  $w$ is weakly increasing relative to $\prec $.
\item (FQ2)  At each interface $w_k|w_{k+1}$ between bricks,
 $w_k=w_{k+1}>0$ is forbidden.
\item (FQ3)  At each non-interface $w_jw_{j+1}$ within a brick,
 $w_j=w_{j+1}<0$ is forbidden.
\end{itemize}
Thus, consecutive equal positive letters in $w$ must occur inside
the same brick, while consecutive equal negative letters in $w$
must belong to different bricks. Let $\wneg(w)$ be the number
of occurrences of negative letters in $w$.  Define 
\[ \FQ_{\al}[\mcA^\prec ]=\GF(\mcFQ_{\al}[\mcA^{\prec}])
 =\sum_{w\in\mcFQ_{\al}[\mcA^\prec ]} (-1)^{\wneg(w)}\wt(w). \]
\end{definition}

\begin{example}\label{ex:FQ-pleth}
Let $\mcA^{\prec}$ be $\mcX_2(z-1)^{<_1}=\{1\prec\ov{1}\prec 2\prec\ov{2}\}$, 
where the displayed letters have respective signed weights 
$+zx_1$, $-x_1$, $+zx_2$, $-x_2$ and are ordered as shown. 
The set $\mcFQ_{(1,2)}[\mcA^{\prec}]$ contains these words:
\[ 1|\ov{1}\,2\quad
 1|\ov{1}\,\ov{2}\quad
 \ov{1}|\ov{1}\,2 \quad
 \ov{1}|\ov{1}\,\ov{2} \quad
 1|2\,2 \quad
 1|2\,\ov{2} \quad
 \ov{1}|2\,2 \quad
 \ov{1}|2\,\ov{2}. \]
Thus, $\FQ_{(1,2)}[\mcA^{\prec}]=x_1^2x_2(-z^2+2z-1)+x_1x_2^2(z^3-2z^2+z)$.
The set $\mcFQ_{(2,1)}[\mcA^{\prec}]$ contains these words:
\[ 1\,1|\ov{1}\quad
   1\,\ov{1}|\ov{1}\quad
   1\,1|2\quad
   1\,1|\ov{2}\quad
   1\,\ov{1}|2\quad
   1\,\ov{1}|\ov{2}\quad
   1\,2|\ov{2}\quad
   1\,\ov{2}|\ov{2} \quad
 \ov{1}\,2|\ov{2} \quad
 \ov{1}\,\ov{2}|\ov{2} \quad
  2\,2|\ov{2} \quad
  2\,\ov{2}|\ov{2}. \]
Here, $\FQ_{(2,1)}[\mcA^{\prec}]=x_1^3(-z^2+z)+x_1^2x_2(z^3-2z^2+z)
  +x_1x_2^2(-z^2+2z-1)+x_2^3(-z^2+z)$.
\end{example}


\subsection{Combinatorial Model for $M_{\al}[\mcA^{\prec}]$}
\label{subsec:model-M-pleth}

We now present a second definition for quasisymmetric plethysms
involving an ordered combinatorial alphabet $\mcA^{\prec}$.

\begin{definition}[Combinatorial Formula for {$M_{\al}[\mcA^\prec ]$}]
\label{def:M-pleth}
For $\al\in\Comp(n)$, let $\mcM_{\al}[\mcA^\prec ]$ be the following set 
of signed, weighted objects.  
An object is an $\al$-word $w=w_1w_2\cdots w_n$ in $\mcA$ satisfying:
\begin{itemize}
\item (M1)  $w$ is weakly increasing relative to $\prec $.
\item (M2)  At each interface $w_k|w_{k+1}$ between bricks,
 $w_k=w_{k+1}>0$ is forbidden.
\item (M3)  At each non-interface $w_jw_{j+1}$ within a brick,
 $w_j=w_{j+1}$ is required.
\end{itemize}
Thus, all bricks in these words are constant, and two consecutive
bricks are allowed to contain the same negative letter but not the
same positive letter. Let $\nb(w)$ be the number of bricks in $w$ containing
a negative letter (call these \emph{negative bricks}).  Define 
\[ M_{\al}[\mcA^\prec ]=\GF(\mcM_{\al}[\mcA^{\prec}])
    =\sum_{w\in\mcM_{\al}[\mcA^\prec ]} (-1)^{\nb(w)}\wt(w). \]
\end{definition}

\begin{example}\label{ex:M-pleth}
Taking $\mcA^{\prec}=\mcX_2(z-1)^{<_1}=\{1\prec\ov{1}\prec 2\prec\ov{2}\}$, 
the set $\mcM_{(1,2)}[\mcA^{\prec}]$ contains these words:
\[ 1|\ov{1}\,\ov{1}\quad
 \ov{1}|\ov{1}\,\ov{1}\quad
   1|2\,2 \quad
 \ov{1}|2\,2 \quad
   1|\ov{2}\,\ov{2}\quad
 \ov{1}|\ov{2}\,\ov{2}\quad
   2|\ov{2}\,\ov{2}\quad
 \ov{2}|\ov{2}\,\ov{2}.
\] 
So $M_{(1,2)}[\mcA^{\prec}]=x_1^3(-z+1)+x_1x_2^2(z^3-z^2-z+1)+x_2^3(-z+1)$.
The set $\mcM_{(2,1)}[\mcA^{\prec}]$ contains these words:
\[ 1\,1|\ov{1}\quad
 \ov{1}\,\ov{1}|\ov{1}\quad
   1\,1|2 \quad
   1\,1|\ov{2}\quad
 \ov{1}\,\ov{1}|2 \quad
 \ov{1}\,\ov{1}|\ov{2}\quad
   2\,2|\ov{2}\quad
 \ov{2}\,\ov{2}|\ov{2}.
\] 
So $M_{(2,1)}[\mcA^{\prec}]=x_1^3(-z^2+1)+x_1^2x_2(z^3-z^2-z+1)+x_2^3(-z^2+1)$.
\end{example}

\subsection{Bijective Comparison of the Two Models}
\label{subsec:compare-models}

Definitions~\ref{def:FQ-pleth} and~\ref{def:M-pleth}
both extend by linearity to give functions with domain $\QSym$
sending each quasisymmetric $f$ to $f[\mcA^\prec ]$. Our first
main result is a bijective proof that these two functions agree.
Recall ``$\be\leq_r\al$'' means ``$\be$ refines $\al$.''

\begin{theorem}\label{thm:pleth-M-vs-FQ}
For all $\al\in\Comp(n)$ and all ordered combinatorial alphabets $\mcA^{\prec}$,
\[ 
\sum_{\be:\ \be\leq_r\al}
       M_{\be}[\mcA^\prec ] =\FQ_{\al}[\mcA^\prec ] \quad\mbox{ and }
\sum_{\be:\ \be\leq_r\al}
  (-1)^{\ell(\be)-\ell(\al)} \FQ_{\be}[\mcA^\prec ] = M_{\al}[\mcA^\prec ].
\] 
\end{theorem}
\begin{proof}
We prove the first formula by defining a sign-reversing, 
weight-preserving (SRWP) involution $I$ on the set $S$ of pairs $(\be,w)$ 
where $\be\leq_r\al$ and $w\in\mcM_{\be}[\mcA^\prec]$.
Given the object $(\be,w)$, view $w$ as an $\al$-word and
look for the least position $k$ where $w_k=w_{k+1}<0$ with
both letters inside the same $\al$-brick. 

In the case where such $k$ exists, define $I(\be,w)=(\be',w)$
as follows. If $w_k$ and $w_{k+1}$ belong to the same $\be$-brick,
break that brick here by inserting a bar after $w_k$;
if $w_k$ and $w_{k+1}$ belong to consecutive $\be$-bricks,
merge those bricks by deleting the bar after $w_k$.
These actions correspond (respectively) to adding or deleting $k$
from $\sub(\be)$ to get $\sub(\be')$. The action of $I$ preserves
weights since $w$ does not change. Signs are reversed since the
number of negative $\be$-bricks changes by $1$. The new composition $\be'$
still refines $\al$, and $w$ satisfies the rules needed to belong
to $\mcM_{\be'}[\mcA^\prec]$. Finally, $I(\be',w)=(\be,w)$,
so $I$ is an involution.

In the case where no such $k$ exists, $(\be,w)$ is a fixed point of $I$.
Viewing $w$ as an $\al$-word, $w$ can have no consecutive equal negative
letters within the same $\al$-brick, so condition (FQ3) holds.
Each interface between $\al$-bricks is also an interface between $\be$-bricks,
since $\be$ refines $\al$, so condition (FQ2) follows from (M2). Since (FQ1)
also follows from (M1), we conclude that $w\in\mcFQ_{\al}[\mcA^{\prec }]$.
Conversely, for any $w\in\mcFQ_{\al}[\mcA^{\prec }]$, there is exactly one fixed
point $(\be,w)$ of $I$ involving this word $w$.  Specifically, $\be$
must be the unique refinement of $\al$ obtained by 
splitting $\al$-bricks between consecutive positions containing 
two unequal letters and nowhere else.
We see that the number of negative $\be$-bricks in $w$ is the same as
the number of negative letters in $w$. In summary, the map sending $(\be,w)$
to $w$ is a sign-preserving, weight-preserving (SPWP) bijection from 
the set of fixed points of $I$ onto $\mcFQ_{\al}[\mcA^\prec ]$.

To prove the second formula, we define a SRWP involution $J$ on the set $T$
of pairs $(\be,w)$ where $\be\leq_r\al$ and $w\in\mcFQ_{\be}[\mcA^\prec]$.
Such a pair has sign $(-1)^{\ell(\be)-\ell(\al)+\wneg(w)}$ and weight $\wt(w)$.
This time, we look for the least position $k$ in $w$ where $w_k,w_{k+1}$
belong to the same $\al$-brick and $w_k\neq w_{k+1}$.

If such $k$ exists, let $J(\be,w)=(\be',w)$ where we obtain $\be'$ by breaking 
one $\be$-brick or merging two $\be$-bricks at position $k$, as before.
The extra sign factor ensures that this action reverses signs, since
$\ell(\be)$ changes by $1$. Clearly, weights are preserved and doing $J$
again restores $(\be,w)$.

If no such $k$ exists, $(\be,w)$ is a fixed point of $J$, 
and $w$ does belong to $\mcM_{\al}[\mcA^\prec]$. Conversely,
for any $w$ in this set, there is a unique $\be$ refining $\al$ such that
$J$ fixes $(\be,w)$. Specifically, $\be$ must refine $\al$ so that
each occurrence of a negative letter is by itself in its own $\be$-brick,
while any $\al$-brick containing copies of the same positive letter
remains as one unbroken $\be$-brick. Each negative $\al$-brick of length $L$
contributes $-1$ to the sign of $w$ in $\mcM_{\al}[\mcA^\prec]$.
With $\be$ as described here, breaking this brick at $L-1$ places
contributes $L-1$ to $\ell(\be)-\ell(\al)$, and the negative letters
in this brick contribute $L$ to $\wneg(w)$.
Thus, this part of the object also contributes a net sign of $-1$
in $\sgn(\be,w)$. This means that the map from fixed points of $J$ to
$\mcM_{\al}[\mcA^\prec]$ preserves signs (as well as weights), as needed.
\end{proof}

\begin{example}
Let $\al=(3,4,3)$ and $\mcA^{\prec}=\mcX(z-1)^{<_1}$.
We display a pair $(\be,w)$ by putting bars between $\be$-bricks in $w$
and an extra bar between $\al$-bricks. We find, for example,
\[ I(\,1|\ov{1}\,\ov{1}||\ov{1}|2\,2\,2||\ov{2}\,\ov{2}|3\,)
    =\,1|\ov{1}|\ov{1}||\ov{1}|2\,2\,2||\ov{2}\,\ov{2}|3. \]
One fixed point of $I$ is $1\,1|\ov{1}||\ov{1}|2\,2\,2||\ov{2}|3\,3$;
this corresponds to the $\al$-word $1\,1\,\ov{1}|\ov{1}\,2\,2\,2|\ov{2}\,3\,3$
in $\mcFQ_{\al}[\mcA^{\prec}]$.  As an illustration of $J$, we compute
\[ J(\,1\,1\,1||\ov{1}|\ov{1}|2\,2||\ov{2}|\ov{2}\,3\,)
    =\,1\,1\,1||\ov{1}|\ov{1}\,2\,2||\ov{2}|\ov{2}\,3. \]
A typical word in $\mcM_{\al}[\mcA^{\prec}]$ is 
$1\,1\,1|\ov{1}\,\ov{1}\,\ov{1}\,\ov{1}|\ov{1}\,\ov{1}\,\ov{1}$,
which corresponds to the object 
$1\,1\,1||\ov{1}|\ov{1}|\ov{1}|\ov{1}||\ov{1}|\ov{1}|\ov{1}$ fixed by $J$.
\end{example}

Now we can define plethysm by $\mcA^{\prec}$ applied to any
quasisymmetric input.

\begin{definition}[Quasisymmetric Plethysm]\label{def:qsym-pleth}
For any quasisymmetric function $f$, write $f=\sum_{\al} b_{\al}M_{\al}
=\sum_{\al} c_{\al}\FQ_{\al}$ for suitable scalars $b_{\al}$, $c_{\al}$. Define
\[ f[\mcA^\prec]=\sum_{\al} b_{\al}M_{\al}[\mcA^\prec]
                =\sum_{\al} c_{\al}\FQ_{\al}[\mcA^\prec]. \]
Theorem~\ref{thm:pleth-M-vs-FQ} and the expansions~\eqref{eq:M-vs-FQ}
ensure that these two formulas for $f[\mcA^\prec]$ agree.
\end{definition}


\subsection{Plethysm on Monomial Symmetric Functions}
\label{subsec:pleth-m_la}

Recall that the monomial symmetric function $m_{\la}$
is the sum of all $M_{\al}$ satisfying $\sort(\al)=\la$.
Applying Definition~\ref{def:qsym-pleth} to this case, we 
obtain the following combinatorial interpretation of $m_{\la}[\mcA^{\prec}]$.

\begin{prop}[Combinatorial Formula for {$m_{\la}[\mcA^{\prec}]$}]
\label{prop:pleth-m_la}
For $\la\in\Par(n)$, let $\mcm_{\la}[\mcA^{\prec}]$ be the following
set of signed weighted objects. 
An object is a word $w=w_1w_2\cdots w_n$ in $\mcA$ divided into $\al$-bricks
for some composition $\al$ with $\sort(\al)=\la$, such that $w$
is weakly increasing relative to $\prec$, each $\al$-brick is constant,
and consecutive bricks may contain equal negative letters but not
equal positive letters. Defining $\nb(w)$ and $\wt(w)$ as before,
\begin{equation}\label{eq:pleth-m_la}
 m_{\la}[\mcA^\prec ]=\GF(\mcm_{\la}[\mcA^\prec])
   =\sum_{w\in\mcm_{\la}[\mcA^\prec ]} (-1)^{\nb(w)}\wt(w). 
\end{equation}
\end{prop}

\begin{example}
Continuing Example~\ref{ex:M-pleth}, we find
\[ m_{(2,1)}[\mcA^{\prec}]
=(x_1^3+x_2^3)(-z^2-z+2)+(x_1x_2^2+x_1^2x_2)(z^3-z^2-z+1). \]
\end{example}

The next result shows that the value of $m_{\la}[\mcA^{\prec}]$
is independent of the total ordering $\prec$ on the combinatorial
alphabet $\mcA$. 

\begin{theorem}[Order Independence of Symmetric Plethysm]
\label{thm:order-indep}
For any total orderings $\prec$ and $\prec'$ on $\mcA$ and all $\la\in\Par(n)$,
there is a SPWP bijection from $\mcm_{\la}[\mcA^{\prec}]$ onto
$\mcm_{\la}[\mcA^{\prec'}]$. Hence, for any symmetric function $f$,
$f[\mcA^{\prec}]=f[\mcA^{\prec'}]$.
\end{theorem}
\begin{proof}
An object $w\in\mcm_{\la}[\mcA^{\prec}]$ is a weakly increasing word
(relative to $\prec$) consisting of constant $\al$-bricks where 
$\sort(\al)=\la$. Form $w'$ by rearranging these bricks to get a weakly 
increasing word (relative to $\prec'$). Any bricks in $w$ containing the
same (necessarily negative) letter are transferred to $w'$ in the same order 
they appear in $w$. The output $w'$ is a $\ga$-word for some composition
$\ga$ that also sorts to $\la$. The map from $w$ to $w'$ is evidently
SPWP and reversible. It follows that 
$m_{\la}[\mcA^{\prec}]=m_{\la}[\mcA^{\prec'}]$. The same identity
holds for any symmetric $f$ by linearity, since $(m_{\la}:\la\in\Par(n))$
is a basis for $\Sym^n$.
\end{proof}

\begin{example}
Let $\la=(3,2,2,2,2,1,1)$ and $\mcA=\mcX(z-1)$. The word
\[ w=1\,1|\ov{1}|\ov{1}\,\ov{1}|2|\ov{2}\,\ov{2}|3\,3\,3|\ov{4}\,\ov{4}
     \in\mcm_{\la}[\mcA^{<_1}] \]
corresponds to the word
\[ w'=1\,1|2|3\,3\,3|\ov{4}\,\ov{4}|\ov{2}\,\ov{2}|\ov{1}|\ov{1}\,\ov{1}
     \in\mcm_{\la}[\mcA^{<_2}]. \]
\end{example}

\section{Comparison of Quasisymmetric and Classical Plethysm}
\label{sec:pleth-comb-alg}

Given a combinatorial alphabet $\mcA$ and a symmetric function $f$, 
we recall the classical algebraic definition of the plethysm $f[\mcA]$.
(See~\cite{expose} for an in-depth treatment.)
Each $f\in\Sym^n$ can be written as a linear combination
$f=\sum_{\la\in\Par(n)} c_{\la}p_{\la}$ for uniquely determined scalars
$c_{\la}$ in whatever field $\F$ of coefficients we are using.
Here we always assume $\F$ has characteristic zero and there is a ring
of formal series with coefficients in $\F$ containing all $\wt(a)$
for $a\in\mcA$.
Define $f[\mcA]$ by replacing each occurrence of $p_k$ in the expression 
$f=\sum_{\la} c_{\la}\prod_i p_{\la_i}$
by $p_k[\mcA]=\sum_{a\in \mcA} \sgn(a)\wt(a)^k$.

Since $\GF(\mcA)$ formally converges absolutely, the order of the 
summands in $\sum_{a\in \mcA} \sgn(a)\wt(a)^k$ can be rearranged without
changing the value of the plethysm $p_k[\mcA]$.
Thus, the plethysm operation $f[\mcA]$ acting on a symmetric function $f$
has output that is independent of any ordering of the combinatorial 
alphabet $\mcA$.

\begin{theorem}\label{thm:compare-pleth}
For all symmetric functions $f$ and combinatorial alphabets $\mcA$
with ordering $\prec$, the combinatorially-defined $f[\mcA^{\prec}]$
equals the classical plethysm $f[\mcA]$.
\end{theorem}

This theorem was already shown (for finite alphabets)
in~\cite[Sec.~4.5, Thm.~11]{expose} by 
verifying the equality for each $f$ in the Schur basis of $\Sym$.
Versions of the result for $\mcX-\mcY$ also appear
in~\cite[Cor.~2.4.3]{HHLRU} and~\cite[Prop.~4.2]{HHL-mac}.
We give a new bijective proof of Theorem~\ref{thm:compare-pleth}
in this section that confirms the equality on the power-sum basis of $\Sym$. 
The proof first provides combinatorial models for:
\begin{itemize}
\item the classical plethysm $p_{\mu}[\mcA]$;
\item the $M_{\al}$-expansion of $p_{\mu}$;
\item the quasisymmetric plethysm $p_{\mu}[\mcA^\prec]$.
\end{itemize}
We then find a SRWP involution on the third model whose
fixed points correspond to the first model.

\subsection{Combinatorial Model for the Classical Plethysm {$p_{\mu}[\mcA]$}}
\label{subsec:model-old-pmu}

Given $\mu\in\Par(n)$ with $\ell$ parts, recall the diagram of $\mu$ 
consists of $\ell$ rows of boxes with $\mu_i$ boxes in row $i$ from the top.
We regard row $i$ as a \emph{labeled brick} with label $i$ and length $\mu_i$.
Given the combinatorial alphabet $\mcA$, for each brick labeled $i$,
we choose some letter $a\in\mcA$ (depending on $i$) and fill all cells in 
that brick with $\mu_i$ copies of $a$. Typographically, we write such a 
filled labeled brick using notation such as $[aaaaa]^i$.
A brick of length $k$ filled with copies of $a$ has signed weight
$\sgn(a)\wt(a)^k$. The signed weight of the entire filled diagram
is the product of the signed weights of the bricks appearing in it. Call such 
a filling of the diagram of $\mu$ a \emph{constant-row brick tabloid (CBT)}
of shape $\mu$ over the alphabet $\mcA$. Let $\CBT^{\mcA}(\mu)$
be the set of such objects.  By the definition of classical
plethysm given at the start of this section, we see that
\begin{equation}\label{eq:model-old-pmu}
 p_{\mu}[\mcA]=\GF(\CBT^{\mcA}(\mu))
  =\sum_{T\in\CBT^{\mcA}(\mu)} \sgn(T)\wt(T). 
\end{equation}

Given a total ordering $\prec$ on $\mcA$, we define an object called
the \emph{one-row presentation} of a CBT $T\in\CBT^{\mcA}(\mu)$
relative to this ordering. We lay down the filled bricks in $T$
in one row so that the filled values weakly increase from left to right.
Bricks filled with the same positive value are laid down in increasing order
of their labels, while bricks filled with the same negative value are laid
down in decreasing order of their labels. 
The resulting object is a $\be$-word $w$ for some $\be$ 
rearranging $\mu$, together with the extra data of the brick labels.
Clearly, $T$ is uniquely determined from its one-row presentation
relative to any ordering of $\mcA$. 

\begin{example}
Let $\mcA=\{a\prec b\prec c\}$ where the letters have signed weights
$+x$ for $a$, $-y^2$ for $b$, and $+z$ for $c$.
By definition, $p_{(4,4,2)}[\mcA]=(x^4-y^8+z^4)^2(x^2-y^4+z^2)$.
Here are two of the 27 objects in $\CBT^{\mcA}(4,4,2)$:
\[ \tableau{a&a&a&a \\
            c&c&c&c \\
            a&a} \qquad 
   \tableau{c&c&c&c \\
            a&a&a&a \\ 
            b&b} \]
The one-row presentations for these two objects are
$[aaaa]^1[aa]^3[cccc]^2$ and $[aaaa]^2[bb]^3[cccc]^1$, respectively.
The signed weights are $+x^6z^4$ for the first object
and $-x^4y^4z^4$ for the second object.
\end{example}

\subsection{Combinatorial Model for $M_{\al}$-Expansion of $p_{\mu}$}
\label{subsec:comb-p-in-M}

Consider the special case where $\mcA$ is the positive alphabet
$\mcX=\Z_{>0}$ with $\wt(i)=x_i$ for $i>0$.
The algebraic definition of plethysm shows that 
$p_k[\mcX]=\sum_{i\geq 1} x_i^k=p_k$ for all $k>0$ and hence
$p_{\mu}[\mcX]=p_{\mu}$ for all partitions $\mu$. In particular,
$\CBT^\mcX(\mu)$ gives a combinatorial model for $p_{\mu}$.

The \emph{content} of $T\in\CBT^{\mcX}(\mu)$
is the sequence $(c_1,c_2,\ldots)$, where $c_j$ is the number of times $j$ 
occurs in $T$.  For any exponent sequence $\ga$, 
let $\CBT(\mu,\ga)$ be the set of $T\in\CBT^\mcX(\mu)$ with content $\ga$. 
These are exactly the objects with weight $\xx^{\ga}$,
so the coefficient of $\xx^{\ga}$ in $p_{\mu}$ is $|\CBT(\mu,\ga)|$. 
Write $\xx^{\ga}=x_{i_1}^{e_1}\cdots x_{i_s}^{e_s}$
where $i_1<\cdots<i_s$ and $e_1,\ldots,e_s>0$. 
Let $\al=(e_1,\ldots,e_s)\in\Comp(n)$, so that 
$\xx^{\al}$ is the compressed monomial for $\xx^{\ga}$.
We form the \emph{compression of $T$} by
replacing each occurrence of $i_j$ in $T$ by $j$, for $j=1,2,\ldots,s$.
Compression gives a bijection from $\CBT(\mu,\ga)$ to $\CBT(\mu,\al)$. 
This gives a bijective proof that $p_{\mu}$ is quasisymmetric
and that $p_{\mu}=\sum_{\al\in\Comp(n)} |\CBT(\mu,\al)|M_{\al}$.

Each $T\in\CBT(\mu,\al)$ has a one-row presentation $w$
using the standard ordering on $\Z_{>0}$. 
The word $w$ (disregarding bricks and their labels) must consist of
$\al_1$ copies of $1$, then $\al_2$ copies of $2$, and so on.
For use in the next step of the proof, it is convenient to
erase this word altogether. From now on, we regard an object
in $\CBT(\mu,\al)$ as a row of unfilled \emph{meta-bricks} of lengths
$\al_1,\al_2,\ldots$ (in this order) that are decomposed into
labeled bricks coming from $\dg(\mu)$. There is an unfilled labeled
brick with label $i$ and length $\mu_i$ for each positive part of $\mu$.
Each such brick is used exactly once, fitting entirely within
some meta-brick, and brick labels increase within each meta-brick.
We may view these objects as empty \emph{shells} (containing the metadata
of the $\al$-meta-bricks and the labeled $\mu$-bricks) that get
filled with letters from the combinatorial alphabet $\mcA^{\prec}$
in the next stage of the proof.
(E\u{g}ecio\u{g}lu and Remmel give a related combinatorial
expression for the $m$-expansion of $p_{\mu}$ in~\cite[Thm.~2.8]{eg-rem}.
In their work, $\al$ is a partition $\la$, and each $\al$-meta-brick
corresponds to a row of $\dg(\la)$ filled with some $\mu$-bricks.)

\begin{example}\label{ex:shells}
Let $\mu=(2,2,2,1,1)$ and $\al=(3,4,1)$. 
The coefficient of $\xx^{\al}=x_1^3x_2^4x_3^1$ in $p_{\mu}$ is $6$.
Here are the six filled diagrams in $\CBT(\mu,\al)$:
\[ \tableau{ 1&1 \\
             2&2 \\
             2&2 \\
             1 \\
             3 } \qquad
   \tableau{ 2&2 \\
             1&1 \\
             2&2 \\
             1 \\
             3 } \qquad
   \tableau{ 2&2 \\
             2&2 \\
             1&1 \\
             1 \\
             3 } \qquad
   \tableau{ 1&1 \\
             2&2 \\
             2&2 \\
             3 \\
             1 } \qquad
   \tableau{ 2&2 \\
             1&1 \\
             2&2 \\
             3 \\
             1 } \qquad
   \tableau{ 2&2 \\
             2&2 \\
             1&1 \\
             3 \\
             1 } \]
The corresponding one-row shells look like this:
\[ [\bullet\bullet]^1[\bullet]^4\Big|[\bullet\bullet]^2[\bullet\bullet]^3 
	\Big|[\bullet]^5 \qquad
   [\bullet\bullet]^2[\bullet]^4\Big|[\bullet\bullet]^1[\bullet\bullet]^3 
	\Big|[\bullet]^5 \qquad
   [\bullet\bullet]^3[\bullet]^4\Big|[\bullet\bullet]^1[\bullet\bullet]^2 
	\Big|[\bullet]^5 \]
\[ [\bullet\bullet]^1[\bullet]^5\Big|[\bullet\bullet]^2[\bullet\bullet]^3 
	\Big|[\bullet]^4 \qquad
   [\bullet\bullet]^2[\bullet]^5\Big|[\bullet\bullet]^1[\bullet\bullet]^3 
	\Big|[\bullet]^4 \qquad
   [\bullet\bullet]^3[\bullet]^5\Big|[\bullet\bullet]^1[\bullet\bullet]^2 
	\Big|[\bullet]^4 \]
\end{example}

\subsection{Combinatorial Model for {$p_{\mu}[\mcA^{\prec}]$}}
\label{subsec:comb-qsym-p}

We have just shown that $p_{\mu}=\sum_{\al\in\Comp(n)} |\CBT(\mu,\al)|M_{\al}$.
To compute $p_{\mu}[\mcA^{\prec}]$ via the first formula in
Definition~\ref{def:qsym-pleth}, we replace each $M_{\al}$ in the
linear combination by $M_{\al}[\mcA^{\prec}]$. 
Here is the combinatorial model for the resulting expression.
Given $\mu\in\Par(n)$, pick any $\al\in\Comp(n)$ and any shell
structure $S$ (as described above) consisting of $\al$-meta-bricks
decomposed into labeled $\mu$-bricks. Fill this shell with an
$\al$-word $w\in\mcM_{\al}[\mcA^{\prec}]$ satisfying the conditions
in Definition~\ref{def:M-pleth} (relative to the $\al$-meta-bricks).
Following that definition, the entire object $(\al,S,w)$ 
has weight $\wt(w)$ and sign $(-1)^{\nb(\al,w)}$, where 
$\nb(\al,w)$ is the number of negative meta-bricks.
Let $\mcp_{\mu}[\mcA^{\prec}]$ be the set of such signed weighted objects.
So far, we have shown
\[ p_{\mu}[\mcA^{\prec}]=\sum_{(\al,S,w)\in\mcp_{\mu}[\mcA^{\prec}]}
   (-1)^{\nb(\al,w)}\wt(w). \]

\begin{example}\label{ex:shell2}
Take $\mcA^{\prec}$ to be $\mcX(z-1)^{<_1}$.
Continuing Example~\ref{ex:shells},
here are two typical objects in $\mcp_{\mu}[\mcA^{\prec}]$ obtained
by filling in the first and fifth shells displayed there:
\[ [1\,1]^1[1]^4\Big|[\ov{1}\,\ov{1}]^2[\ov{1}\,\ov{1}]^3\Big|[\ov{1}]^5\qquad
   [\ov{1}\,\ov{1}]^2[\ov{1}]^5\Big|[2\,2]^1[2\,2]^3\Big|[\ov{2}]^4 \]
These objects have signed weights $(-1)^2z^3x_1^8$ and $(-1)^2z^4x_1^3x_2^5$.
\end{example}

\subsection{Involution Comparing the Models}
\label{subsec:invo-psum}

To complete the proof of Theorem~\ref{thm:compare-pleth},
we define a SRWP involution $I$ on $\mcp_{\mu}[\mcA^{\prec}]$
and a SPWP bijection from the fixed points of $I$ to $\CBT^{\mcA}(\mu)$.
Let $I$ act on input $(\al,S,w)$ as follows.
Look for the least position $k$ (if any) such that $w_k$ and $w_{k+1}$
belong to different $\mu$-bricks, the label of the brick containing $w_k$
is less than the label of the brick containing $w_{k+1}$, and $w_k=w_{k+1}<0$.

In the case where such $k$ exists, define $I(\al,S,w)=(\al',S',w)$ as follows.
If $w_k$ and $w_{k+1}$ belong to different $\al$-meta-bricks, merge these
two meta-bricks and the corresponding parts of $\al$ to obtain $\al'$ and $S'$.
If $w_k$ and $w_{k+1}$ belong to the same $\al$-meta-brick, split this
meta-brick and the corresponding part of $\al$ between positions $k$ and $k+1$.
It is routine to check that the new object still obeys all the rules
and has the same weight and opposite sign as the input. Doing $I$ again
restores the original input.

In the case where no such $k$ exists, declare $(\al,S,w)$ to be a fixed 
point of $I$. Each fixed point must have the following special structure.
If two consecutive $\mu$-bricks contain the same negative letter $b<0$, 
then the second brick's label must be less than the first brick's label.
Since $\mu$-bricks within the same meta-brick always have increasing labels,
all occurrences of $b$ must occur in a consecutive sequence of $\mu$-bricks
with decreasing labels, where each of these $\mu$-bricks
is the sole brick inside an $\al$-meta-brick. On the other hand,
all occurrences of the same positive letter $a>0$ must occur within
some $\mu$-bricks, all enclosed within a single $\al$-meta-brick.
It follows that the composition $\al$ and the associated configuration
of meta-bricks is uniquely determined from the underlying data consisting
of the word $w$ and its decomposition into labeled $\mu$-bricks.
But the latter information is exactly the one-row presentation (relative
to $\prec$) of an object $T$ in $\CBT^{\mcA}(\mu)$. Thus fixed points
of $I$ do correspond bijectively to $\CBT^{\mcA}(\mu)$. The correspondence
preserves weights since $w$ does not change. It preserves signs since,
for a fixed point $(\al,S,w)$ as described above, the number of 
negative $\al$-meta-bricks is the same as the number of negative $\mu$-bricks.
This concludes the proof of Theorem~\ref{thm:compare-pleth}.

\begin{example}
Continuing Example~\ref{ex:shell2}, the two objects shown there are sent 
by $I$ to:
\[ [1\,1]^1[1]^4\Big|[\ov{1}\,\ov{1}]^2\Big|[\ov{1}\,\ov{1}]^3\Big|[\ov{1}]^5
\qquad
   [\ov{1}\,\ov{1}]^2\Big|[\ov{1}]^5\Big|[2\,2]^1[2\,2]^3\Big|[\ov{2}]^4 \]
\end{example}

\begin{example}
For $\mu=(3,3,3,2,2,2,2,1,1)$ and $\mcA=\mcX(z-1)^{<_2}$, 
here is the one-row presentation $w$ of one object in $\CBT^{\mcA}(\mu)$:
\[ [2\,2]^4[3\,3\,3]^1[3\,3]^5[3]^8[\ov{4}]^9[\ov{4}\,\ov{4}]^7
[\ov{4}\,\ov{4}\,\ov{4}]^3[\ov{1}\,\ov{1}]^6[\ov{1}\,\ov{1}\,\ov{1}]^2. \]
The corresponding fixed point $(\al,S,w)$ is 
\[ [2\,2]^4\Big|[3\,3\,3]^1[3\,3]^5[3]^8\Big|[\ov{4}]^9\Big|[\ov{4}\,\ov{4}]^7
\Big|[\ov{4}\,\ov{4}\,\ov{4}]^3\Big|[\ov{1}\,\ov{1}]^6
\Big|[\ov{1}\,\ov{1}\,\ov{1}]^2, \]
where $\al=(2,6,1,2,3,2,3)$.
\end{example}

\section{Matrices for Plethysm Operators}
\label{sec:mat-pleth}

For applications to Macdonald polynomials~\cite{HHL-mac,loehr-qtmac}, 
we are especially interested in the linear operators on $\Sym^n$ and $\QSym^n$
sending input $f$ to output $f[\mcX(z-1)^\prec]$. This section develops 
combinatorial formulas for the entries in the matrices representing
these operators using various input and output bases. First, though,
we must address this technical question: for a quasisymmetric input $f$,
when is the output $f[\mcX(z-1)^\prec]$ also quasisymmetric?

\subsection{Quasisymmetry via Compression Maps}
\label{subsec:qsym-via-compr}

Let $\prec$ be any total ordering of the
signed alphabet $\mcA=\mcX(z-1)=\{1,2,3,\ldots,\ov{1},\ov{2},\ov{3},\ldots\}$.
Definition~\ref{def:M-pleth} gives a combinatorial model 
$\mcM_{\al}[\mcX(z-1)^\prec]$ for the plethysm $M_{\al}[\mcX(z-1)^\prec]$.
Given a word $w=w_1w_2\cdots w_n$ in this model,
the \emph{absolute content} of $w$ is the sequence $c(w)=(c_1,c_2,\ldots)$
where $c_i$ counts all the occurrences of $i$ and $\ov{i}$ in $w$.
The \emph{content monomial} of $w$ is 
$\xx^{c(w)}=\prod_{i\geq 1} x_i^{c_i}=\prod_{k=1}^n x_{|w_k|}$.
Throughout this section, we separate the content monomial from the rest of
the weight of $w$. Writing $\pos(w)$ for the number of positive letters
in $w$ and $\nb(w)$ for the number of negative $\al$-bricks in $w$, we have
\[ M_{\al}[\mcX(z-1)^\prec]=\sum_{w\in\mcM_{\al}[\mcX(z-1)^\prec]}
    (-1)^{\nb(w)}z^{\pos(w)}\xx^{c(w)}. \]
For any content vector $\ga$, let $\mcM^{\prec}(\al,\ga)$ be the set of
words $w\in\mcM_{\al}[\mcX(z-1)^\prec]$ having content $\ga$,
with $\sgn(w)=(-1)^{\nb(w)}$ and $\wt(w)=z^{\pos(w)}$.
The coefficient of $\xx^{\ga}$ in $M_{\al}[\mcX(z-1)^\prec]$
is the signed weighted sum over this set of words.
Define $\mcFQ^{\prec}(\al,\ga)$ similarly, but here the sign
is $(-1)^{\wneg(w)}$ where $\wneg(w)$ is the number of 
occurrences of negative letters in $w$.

Define the \emph{compression} of a content vector $\ga$, written $\compr(\ga)$,
to be the composition obtained by deleting all zero parts from $\ga$.
The monomial $\xx^{\compr(\ga)}$ is the compression of $\xx^{\ga}$.
By definition of quasisymmetric functions in the list of variables
$x_1,x_2,\ldots$, quasisymmetry of $g$ means
that for all $\ga$, the coefficient of $\xx^{\ga}$ in $g$
equals the coefficient of $\xx^{\compr(\ga)}$ in $g$.
To prove quasisymmetry of $M_{\al}[\mcX(z-1)^\prec]$,
it suffices to find a SPWP bijection from $\mcM^{\prec}(\al,\ga)$
to $\mcM^{\prec}(\al,\compr(\ga))$ for all $\al$ and $\ga$.
We do this by compressing $\al$-words, as explained in the next examples.

\begin{example}\label{ex:order1}
Let $\prec$ be the ordering $<_1$ defined in~\eqref{eq:order1}.
For $w\in\mcM^{\prec}(\al,\ga)$, suppose $i_1<i_2<\cdots<i_s$
are the absolute values of the letters that appear in $w$.
Define the \emph{compressed word} $\compr(w)$ by replacing each positive 
letter $i_k$ by $k$ and each negative letter $\ov{i_k}$ by $\ov{k}$. 
It is routine to check that $w\mapsto\compr(w)$ defines a bijection
from $\mcM^{\prec}(\al,\ga)$ to $\mcM^{\prec}(\al,\compr(\ga))$. The key point
is that compression of letters gives a $<_1$-order-preserving bijection
from $\{i_1,\ov{i_1},\ldots,i_s,\ov{i_s}\}$ 
onto $\{1,\ov{1},\ldots,s,\ov{s}\}$, so that
$w$ and $\compr(w)$ are both weakly increasing relative to $<_1$.
We conclude that $M_{\al}[\mcX(z-1)^{<_1}]$ is quasisymmetric for any $\al$.
By linearity, $f[\mcX(z-1)^{<_1}]$ is also quasisymmetric 
for any quasisymmetric input $f$.
\end{example}

\begin{example}\label{ex:order2}
Let $\prec$ be the ordering $<_2$ defined in~\eqref{eq:order2}.
The same compression map from the previous example gives a bijection
from $\mcM^{\prec}(\al,\ga)$ to $\mcM^{\prec}(\al,\compr(\ga))$. Here too,
compression of letters gives a $<_2$-order-preserving bijection
from $\{i_1,\ldots,i_s,\ov{i_s},\ldots,\ov{i_1}\}$
onto $\{1,\ldots,s,\ov{s},\ldots,\ov{1}\}$.
We conclude that $f[\mcX(z-1)^{<_2}]$ is quasisymmetric
for any quasisymmetric input $f$.
\end{example}

\begin{example}
Let $\prec$ be any ordering of $\mcX(z-1)$ such that
\[ 1\prec 2\prec 3\prec \ov{3}\prec\ov{1}\prec\ov{2}. \]
We show that $M_{(1,2)}[\mcX(z-1)^\prec]$ is \emph{not} quasisymmetric
by comparing the coefficients of $x_1x_3^2$ and $x_1x_2^2$.
The objects of content $(1,0,2)$ are $1|33$ and $1|\ov{3}\,\ov{3}$,
so the coefficient of $x_1x_3^2$ is $z^3-z$.
The objects of content $(1,2)$ are $1|22$ and $1|\ov{2}\,\ov{2}$
and $\ov{1}|\ov{2}\,\ov{2}$,
so the coefficient of $x_1x_2^2$ is $z^3-z+1$.
\end{example}

\begin{example}
For symmetric inputs $g$, we already know $g[\mcX(z-1)]$ does not depend on
any ordering of the signed alphabet. The output here is symmetric,
not just quasisymmetric. This is most easily checked on the power-sum
basis. Note that $p_k[\mcX(z-1)]=p_k(z^k-1)$ and hence
$p_{\mu}[\mcX(z-1)]=p_{\mu}\prod_{i\geq 1} (z^{\mu_i}-1)$,
which is symmetric since $z$ belongs to the field $\F$ of scalars.
\end{example}

\subsection{Matrices for Quasisymmetric Plethysms}
\label{subsec:mat-qsym-pleth}

Suppose $T:\QSym^n\rightarrow\QSym^n$ is an $\F$-linear map 
and $B=\{B_{\al}:\al\in\Comp(n)\}$ and $C=\{C_{\al}:\al\in\Comp(n)\}$
are bases of $\QSym^n$. We write $\trmat{T}{B}{C}$ for the
\emph{matrix of $T$ using input basis $B$ and output basis $C$}.
For $\al,\be\in\Comp(n)$,
the entry in row $\be$, column $\al$ of this matrix is defined to
be the coefficient of $C_{\be}$ when $T(B_{\al})$ is expressed
as a linear combination of elements in the basis $C$. 
When $T$ is the identity map, $\trmat{\id}{B}{C}$ is called a 
\emph{transition matrix}. Similar notation is used later for
linear maps on $\Sym^n$.

For example, the expansions~\eqref{eq:M-vs-FQ} tell us the transition 
matrices between the $M$-basis and $\FQ$-basis of $\QSym^n$. Let 
$\chi(\be\leq_r\al)$ be $1$ if $\be$ refines $\al$ and $0$ otherwise. 
The $\be,\al$-entry of $\trmat{\id}{\FQ}{M}$ is $\chi(\be\leq_r\al)$,
while the $\be,\al$-entry of $\trmat{\id}{M}{\FQ}$ is
$(-1)^{\ell(\be)-\ell(\al)}\chi(\be\leq_r\al)$.

By Examples~\ref{ex:order1} and~\ref{ex:order2}, there are 
linear operators $P_z^{<_1}$ and $P_z^{<_2}$ on $\QSym^n$ given by 
\[ P_z^{<_1}(f)=f[\mcX(z-1)^{<_1}],\quad
   P_z^{<_2}(f)=f[\mcX(z-1)^{<_2}]\quad\mbox{ for $f\in\QSym^n$.} \]
We can translate the results of~\S\ref{sec:qsym-pleth} into
combinatorial models for the entries of the matrices
$\trmat{P_z^{<_i}}{\FQ}{M}$ and $\trmat{P_z^{<_i}}{M}{M}$ for $i=1,2$.

\begin{theorem}\label{thm:qsym-mats}
Let $\prec$ be $<_1$ or $<_2$.  
\\ (a) For all $\al,\be\in\Comp(n)$,
the entry in row $\be$, column $\al$ of $\trmat{P_z^\prec}{\FQ}{M}$ is 
\[ \GF(\mcFQ^{\prec}(\al,\be))
=\sum_{w\in\mcFQ^{\prec}(\al,\be)} (-1)^{\wneg(w)}z^{\pos(w)},\]
where we sum over $\al$-words of absolute content $\be$ satisfying
the conditions of Definition~\ref{def:FQ-pleth}.
\\ (b) For all $\al,\be\in\Comp(n)$,
the entry in row $\be$, column $\al$ of $\trmat{P_z^\prec}{M}{M}$ is 
\[ \GF(\mcM^{\prec}(\al,\be))=\sum_{w\in\mcM^{\prec}(\al,\be)} (-1)^{\nb(w)}z^{\pos(w)}, \]
where we sum over $\al$-words of absolute content $\be$ satisfying
the conditions of Definition~\ref{def:M-pleth}.
\end{theorem}
\begin{proof}
The $\be,\al$-entry of $\trmat{P_z^\prec}{\FQ}{M}$ is the
coefficient of $M_{\be}$ in the $M$-expansion of $P_z^\prec(\FQ_{\al})$.
This is the coefficient of the monomial $\xx^{\be}$ in 
$\FQ_{\al}[\mcX(z-1)^\prec]$, which is found by summing over words
in $\mcFQ_{\al}[\mcX(z-1)^{\prec}]$ whose absolute content is $\be$.
The second formula in the theorem is proved similarly.
\end{proof}

\begin{example}
Here are sample matrices for $n=3$:
{\small 
\[  \trmat{P_z^{<_1}}{\FQ}{M}= \bbmatrix{ 
          ~ & (3) & (2,1) & (1,2) & (1,1,1) 
\cr (3)     & z^3-z^2 & -z^2+z & 0 & z-1
\cr (2,1)   & z^3-2z^2+z & z^3-2z^2+z & -z^2+2z-1 & -z^2+2z-1
\cr (1,2)   & z^3-2z^2+z & -z^2+2z-1  & z^3-2z^2+z & -z^2+2z-1        
\cr (1,1,1) & (z-1)^3 & (z-1)^3 & (z-1)^3 & (z-1)^3 } \]
\[  \trmat{P_z^{<_2}}{\FQ}{M}= \bbmatrix{ 
          ~ & (3) & (2,1) & (1,2) & (1,1,1) 
\cr (3)     & z^2(z-1) & -z(z-1) & 0 & z-1
\cr (2,1)   & z(z-1)^2 & z^3-2z^2+2z-1 & -z(z-1) & -(z-1)^2
\cr (1,2)   & z(z-1)^2 & -2z(z-1) & z^3-z^2+z-1 & -(z-1)^2
\cr (1,1,1) & (z-1)^3 & (z-1)^3 & (z-1)^3 & (z-1)^3 } \]
\[  \trmat{P_z^{<_1}}{M}{M}= \bbmatrix{ 
          ~ & (3) & (2,1) & (1,2) & (1,1,1) 
\cr (3)     & z^3-1 & 1-z^2 & 1-z & z-1
\cr (2,1)   &  0    & z^3-z^2-z+1 & 0 & -z^2+2z-1
\cr (1,2)   &  0    &   0  & z^3-z^2-z+1 & -z^2+2z-1
\cr (1,1,1) &  0    &   0  &   0   & z^3-3z^2+3z-1 } \]
\[  \trmat{P_z^{<_2}}{M}{M}= \bbmatrix{ 
          ~ & (3) & (2,1) & (1,2) & (1,1,1) 
\cr (3)     & z^3-1 & 1-z^2 & 1-z & z-1
\cr (2,1)   &  0    & z^3-z^2 & 1-z & -z^2+2z-1
\cr (1,2)   &  0    &  -z^2+1 & z^3-z & -z^2+2z-1
\cr (1,1,1) &  0    &   0  &   0   & z^3-3z^2+3z-1 } \] 
}
For the matrices using $<_1$,
the top 3 rows of columns $(2,1)$ and $(1,2)$ follow from the calculations
in Examples~\ref{ex:FQ-pleth} and~\ref{ex:M-pleth}.
To see why the last row of $\trmat{P_z^{<_1}}{\FQ}{M}$ has all entries
$(z-1)^3$, note that (for any $\al$) the words for these entries must 
consist of $\pm 1$ followed by $\pm 2$ followed by $\pm 3$.
Each choice of signed letter contributes a factor $(z-1)$ to the
overall signed weight. The last row of $\trmat{P_z^{<_2}}{\FQ}{M}$ can
be analyzed similarly, but now the ordering of letters depends on
the sign choices made.
\end{example}

\begin{remark}\label{rem:krob1}
The matrix entries of $\trmat{P_z^{<_1}}{M}{M}$ given by
Theorem~\ref{thm:qsym-mats} are dual to formulas of Krob, Leclerc, and Thibon 
for noncommutative symmetric functions of their alphabet $(1-q)A$. 
Specifically, our theorem implies that the entry in row $(n)$, 
column $\al$ of $\trmat{P_z^{<_1}}{M}{M}$ is $(-1)^{\ell(\al)-1}(z^{\al_1}-1)$.
Each entry in a general row $\be$ is a product of such factors,
one for each part of $\be$, if $\al\leq_r\be$, and is zero otherwise.
Setting $q=1/z$ in \cite[Prop.~5.30]{krob97}, 
multiplying by $z^n$, and reversing compositions gives the same entries
in row $(n)$; the other rows follow by multiplicativity. 
The operator $P_z^{<_2}$ is related in a similar way to the difference of 
ordered alphabets in \cite[Def.~4.5]{krob97}, which is defined there
using the antipode of $\QSym$.
\end{remark}

\begin{remark}\label{rem:krob2} 
For a composition $\alpha=(\alpha_1,\ldots,\alpha_s)$, let
$\mathrm{rev}(\alpha)=(\alpha_s,\ldots,\alpha_1)$. Setting $z=0$ in
$P_z^{<_2}$ gives the antipode $S$ of the Hopf algebra $\QSym$.
To see why, note that when $z=0$, only words with all letters negative
contribute to $M_{\alpha}[\mcX(z-1)^{<_2}]$, and $\ov{i}<_2\ov{j}$
means $i>j$. So Definition~\ref{def:M-pleth} gives
\[ S(M_{\alpha})=P_0^{<_2}(M_{\alpha})
   =(-1)^{\ell(\alpha)}\sum_{\beta:\ \mathrm{rev}(\alpha)\leq_r\beta} 
M_{\beta}, \]
which is the formula found independently by Ehrenborg~\cite{ehrenborg} and by
Malvenuto and Reutenauer~\cite{MR1}. 
See~\cite{benedetti} for another derivation of this formula
using sign-reversing involutions.  For general $z$, all positive letters
precede all negative letters in the ordering $<_2$, so
Definition~\ref{def:M-pleth} also gives
\[ P_z^{<_2}(M_{\alpha})=\sum_{k=0}^{s} z^{\alpha_1+\cdots+\alpha_k}
   M_{(\alpha_1,\ldots,\alpha_k)}\cdot S(M_{(\alpha_{k+1},\ldots,\alpha_s)}). \]
\end{remark}

\subsection{Bijective Proofs of Matrix Products}
\label{subsec:bij-mat-prod}

We can restate the formulas in Theorem~\ref{thm:pleth-M-vs-FQ} 
in matrix language.

\begin{theorem}\label{thm:bij-mat-prod}
Let $\prec$ be $<_1$ or $<_2$. 
There are explicit involutions proving the matrix formulas
\[ \trmat{P_z^{\prec}}{M}{M}\cdot\trmat{\id}{\FQ}{M}
  =\trmat{P_z^{\prec}}{\FQ}{M} \quad\mbox{ and }\quad
   \trmat{P_z^{\prec}}{\FQ}{M}\cdot\trmat{\id}{M}{\FQ}
  =\trmat{P_z^{\prec}}{M}{M}.
\]
\end{theorem}
\begin{proof}
Fix $\al,\ga\in\Comp(n)$.  The entry in row $\ga$, column $\al$ of 
$\trmat{P_z^{\prec}}{\FQ}{M}$ is $\GF(\mcFQ^{\prec}(\al,\ga))$. 
The corresponding entry in the product 
$\trmat{P_z^{\prec}}{M}{M}\cdot\trmat{\id}{\FQ}{M}$ is
\[ \sum_{\be\in\Comp(n)} \GF(\mcM^{\prec}(\be,\ga))\chi(\be\leq_r\al)
  =\sum_{\be:\ \be\leq_r\al} \GF(\mcM^{\prec}(\be,\ga)). \]
By restricting the involutions and bijections in the proof of 
Theorem~\ref{thm:pleth-M-vs-FQ} to words having absolute content $\ga$,
we can cancel pairs of objects in 
$\bigcup_{\be:\ \be\leq_r\al} \mcM^{\prec}(\be,\ga)$
and map the surviving fixed points bijectively to $\mcFQ^{\prec}(\al,\ga)$.
This gives a bijective proof of the first matrix formula.
The second formula is proved in the same way, using the 
second part of Theorem~\ref{thm:pleth-M-vs-FQ}.
\end{proof}

\subsection{Matrices for Symmetric Plethysms}
\label{subsec:mat-sym-pleth}

Let $P_z$ be the restriction of $P_z^{\prec}$ to domain and codomain
$\Sym^n$; this map does not depend on the choice of ordering $\prec$.
We have $P_z(f)=f[\mcX(z-1)]$ for symmetric functions $f\in\Sym^n$.
Proposition~\ref{prop:pleth-m_la} translates to the following
combinatorial interpretations for the matrix entries
in $\trmat{P_z}{m}{m}$. Given $\la,\mu\in\Par(n)$, let
$\mcm^\prec(\la,\mu)$ be the set of words in $\mcm_{\la}[\mcA^{\prec}]$
having absolute content $\mu$. Let the signed weight of
$w\in\mcm^\prec(\la,\mu)$ be $(-1)^{\nb(w)}z^{\pos(w)}$.
By taking the coefficient of $\xx^{\mu}$ on both sides
of~\eqref{eq:pleth-m_la}, we see that the entry in
row $\mu$, column $\la$ of $\trmat{P_z}{m}{m}$ is
\[ \GF(\mcm^\prec(\la,\mu))=\sum_{w\in\mcm^\prec(\la,\mu)} 
(-1)^{\nb(w)}z^{\pos(w)}. \]

Although the objects here depend on the ordering $\prec$,
the generating function does not (Theorem~\ref{thm:order-indep}).
We now give another combinatorial description of the entries 
in $\trmat{P_z}{m}{m}$ that makes no reference to the ordering $\prec$.

\begin{definition}\label{def:brick-tabloid}
Given $\la,\mu\in\Par(n)$, a \emph{$(z-1)$-brick tabloid}
of \emph{shape} $\mu$ and \emph{brick-type} $\la$ is a filling $T$
of the diagram of $\mu$ with horizontal bricks of lengths $\la_1,\la_2,\ldots$
such that the first brick in each row can be positive or negative,
while any later bricks in each row must be negative.
A tabloid $T$ using $b$ negative bricks with $c$ cells covered by positive
bricks has sign $\sgn(T)=(-1)^b$ and weight $\wt(T)=z^c$.
Let $\BT_z(\la,\mu)$ be the set of such objects.
\end{definition}

\begin{theorem}\label{thm:brick-tabloid}
For all $\la,\mu\in\Par(n)$, the entry in row $\mu$, column $\la$ 
of $\trmat{P_z}{m}{m}$ is
\[ \GF(\BT_z(\la,\mu))=\sum_{T\in\BT_z(\la,\mu)} \sgn(T)\wt(T). \]
\end{theorem}
\begin{proof}
It suffices to define a SPWP bijection from $\mcm^{<_1}(\la,\mu)$
to $\BT_z(\la,\mu)$. Given a word $w\in\mcm^{<_1}(\la,\mu)$,
transfer the constant bricks labeled $\pm i$ (which collectively contain 
$\mu_i$ letters) into row $i$ of the diagram of $\mu$ in the same
order they appear in $w$. Erase the symbols $i$ inside these bricks,
but use the sign of the letter in the brick to decide if the brick
is positive or negative in the brick tabloid. By the rules for
words in $\mcm^{<_1}(\la,\mu)$, either all bricks in row $i$ are negative
or the first brick is the sole positive brick in row $i$.
It is immediate that this map preserves signs and weights.
The inverse map acts on $T\in\BT_z(\la,\mu)$ by
transferring all the bricks in $T$ to a single new row,
working in order from row $1$ to the end of $\dg(\mu)$ and 
recording an $i$ (with appropriate sign) inside all cells
of the signed bricks that came from row $i$ of the diagram.
\end{proof}

\begin{example}
Figure~\ref{fig:zset3} displays all the $(z-1)$-brick tabloids of 
shape $\mu=(4,4)$ and brick-type $\la=(4,2,2)$,
coloring negative bricks black and positive bricks gray.
\begin{figure}
\begin{center}
\epsfig{file=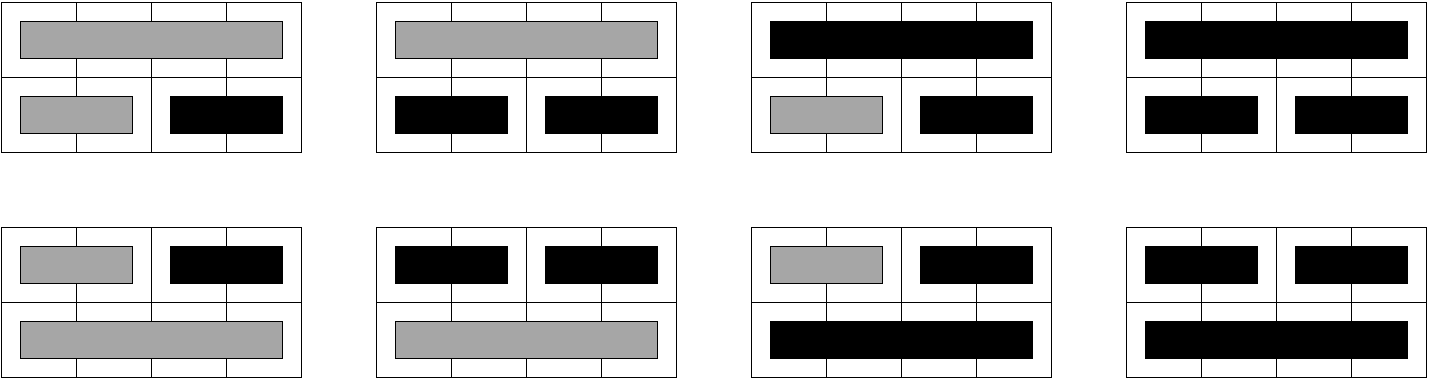,scale=0.5}
\end{center}
\caption{The $(z-1)$-brick tabloids of shape $(4,4)$ and brick-type $(4,2,2)$.}
\label{fig:zset3}
\end{figure}
It follows that the entry in row $\mu$, column $\la$ of $\trmat{P_z}{m}{m}$
is $2(-z^6+z^4+z^2-1)$.
\end{example}

\begin{example}
For $n=4$, we compute:
{\small
\[ \trmat{P_z}{m}{m}= \bbmatrix{ 
     ~ & (4) & (3,1) & (2,2) & (2,1,1) & (1,1,1,1)
\cr (4) & z^4-1 & -z^3-z+2 & -z^2+1 & z^2+2z-3 & -(z-1)
\cr (3,1) & 0 & z^4-z^3-z+1 & 0 & -z^3+3z-2 & (z-1)^2
\cr (2,2) & 0 & 0 & z^4-2z^2+1 & 2(z^2-1)(-z+1) & (z-1)^2
\cr (2,1,1) & 0 & 0 & 0 & (z^2-1)(z-1)^2 & -(z-1)^3
\cr (1,1,1,1) & 0 & 0 & 0 & 0 & (z-1)^4 } \]
}
\end{example}

\begin{remark}\label{rem:krob3} 
Theorem~\ref{thm:brick-tabloid} can also be deduced algebraically
from the commutative version of~\cite[Prop.~5.30]{krob97}, since
$P_z$ is self-adjoint relative to the Hall inner product.
\end{remark}

\begin{remark}\label{rem:forgot}
By a well-known property of classical plethysm~\cite[Theorem~6]{expose},
$(-1)^{|\la|}m_{\la}[-\mcX]$ is $\omega(m_{\la})$, which is called the
\emph{forgotten} symmetric function indexed by $\la$. By setting $z=0$
in Definition~\ref{def:brick-tabloid} and Theorem~\ref{thm:brick-tabloid},
we obtain a combinatorial interpretation for the monomial expansion of
these forgotten symmetric functions. For this specialization, we must always
use negative bricks to ensure no positive power of $z$ ever appears.
We see that for all $\la,\mu\in\Par(n)$, the coefficient of $m_{\mu}$
in $\omega(m_{\la})$ is $(-1)^{n-\ell(\la)}$ times the number of
(unsigned) brick tabloids of shape $\mu$ and brick-type $\la$.
This recovers a result from~\cite{eg-rem}.
\end{remark}

\subsection{Properties of $\trmat{P_z}{m}{m}$}
\label{subsec:prop-Pz-mat}

As suggested by the last example,
the matrices $\trmat{P_z}{m}{m}$ have the following triangularity property.

\begin{prop}
For all $\la,\mu\in\Par(n)$, if the entry in row $\mu$, column $\la$ 
of $\trmat{P_z}{m}{m}$ is nonzero, then $\mu$ dominates $\la$
and hence $\mu\geq\la$ in the lexicographic ordering of partitions.
\end{prop}
\begin{proof}
Consider $\la,\mu$ such that the set $\BT_z(\la,\mu)$ is not empty.
We show $\mu$ dominates $\la$ by checking
$\la_1+\cdots+\la_i\leq\mu_1+\cdots+\mu_i$ for all $i\geq 1$.
Look at any particular $(z-1)$-brick tabloid where $\la$-bricks
fill $\dg(\mu)$. Consider any collection of $i$ bricks of lengths
$\la_1,\ldots,\la_i$. These bricks fit into some rows of $\dg(\mu)$,
say rows $j_1,\ldots,j_s$ where $s\leq i$. Because $\mu$ is a partition,
\[ \la_1+\cdots+\la_i\leq\mu_{j_1}+\cdots+\mu_{j_s}
 \leq\mu_1+\cdots+\mu_s\leq\mu_1+\cdots+\mu_i. \qedhere \]
\end{proof}

We can also compute the diagonal entries and determinant of $\trmat{P_z}{m}{m}$.

\begin{prop}
For all $\mu\in\Par(n)$, the entry in row $\mu$, column $\mu$ of
$\trmat{P_z}{m}{m}$ is $\prod_{k=1}^{\ell(\mu)} (z^{\mu_k}-1)$.
The determinant of $\trmat{P_z}{m}{m}$ is
$\prod_{\mu\in\Par(n)}\prod_{k=1}^{\ell(\mu)} (z^{\mu_k}-1)$.
\end{prop}
\begin{proof}
To make a $(z-1)$-brick tabloid of shape $\mu$ using bricks of
length $\mu_1,\mu_2,\ldots$, we must place a brick of length $\mu_k$ in row $k$
of the diagram for every $k$. This brick could be positive or negative.
Choosing a positive brick contributes $z^{\mu_k}$ to the overall signed
weight, while choosing a negative brick contributes $-1$. Multiplying
the generating functions for all these choices gives the first result.
The second result follows since $\trmat{P_z}{m}{m}$ is upper-triangular
when the partitions indexing rows and columns are listed in lexicographic
order from largest to smallest.
\end{proof}

\begin{prop}
For $\mu\in\Par(n)$, every entry in row $\mu$ of $\trmat{P_z}{m}{m}$ is 
divisible by $(z-1)^{\ell(\mu)}$. The entry in row $\mu$, column $(1^n)$
is $(-1)^{n-\ell(\mu)}(z-1)^{\ell(\mu)}$.
\end{prop}
\begin{proof}
Given $\mu,\la\in\Par(n)$, consider any filling of $\dg(\mu)$ by 
unsigned bricks of lengths $\la_1,\la_2,\ldots$. Each such filling
produces $2^{\ell(\mu)}$ brick tabloids by choosing a sign
for the first brick in each row and making all remaining bricks negative.
The sign choice for a first brick of length $k$ contributes a factor
$z^k-1$ to the generating function for these $2^{\ell(\mu)}$ objects.
Each such factor is divisible by $z-1$, so this generating
function is divisible by $(z-1)^{\ell(\mu)}$. Adding these generating
functions over all choices of the unsigned brick filling, we see
that $\GF(\BT_z(\la,\mu))$ is also divisible by this factor.

In column $\la=(1^n)$, there is only one unsigned brick filling
since all bricks have size $1$. The factors coming from the first
bricks in each row give $(z-1)^{\ell(\mu)}$ while the 
sign factor $(-1)^{n-\ell(\mu)}$ comes from the remaining negative bricks.
\end{proof}

\subsection*{AI Disclaimer}
\label{subsec:AI}

The AI Claude Opus~5.6 searched the research literature for related work 
and drafted Remarks~\ref{rem:refs}, \ref{rem:krob1}, \ref{rem:krob2},
and~\ref{rem:krob3}, which explain how the results of this paper are related 
to earlier work. It also suggested the explicit coefficient formula 
in Remark~\ref{rem:forgot}.  In addition, Claude proofread the paper, 
finding some minor errors and typos, and wrote computer programs to check 
many of the examples as well as Theorems~\ref{thm:bij-mat-prod} 
and~\ref{thm:brick-tabloid} for small values of $n$. 
The author edited and takes responsibility for all of this material. 
The other results and proofs in this paper are the author's own work.


\end{document}